\documentclass[a4paper,11pt,reqno]{amsart}
\usepackage[utf8]{inputenc}
\usepackage[T1]{fontenc}
\usepackage{amsmath,amsthm,mathtools}
\usepackage{newtxtext}
\usepackage[smallerops]{newtxmath}
\usepackage[margin=30mm,top=29mm,bottom=29mm,footskip=14mm]{geometry}
\usepackage{xcolor}
\definecolor{navy}{RGB}{19,64,100}
\usepackage[unicode,colorlinks=true,linkcolor=navy,citecolor=navy,urlcolor=navy,bookmarksnumbered=true,pdfusetitle]{hyperref}

\allowdisplaybreaks[1]
\numberwithin{equation}{section}
\newtheorem{theorem}{Theorem}[section]
\renewcommand{\thetheorem}{\ifnum\value{section}>1 \thesection.\fi\arabic{theorem}}
\newtheorem{proposition}[theorem]{Proposition}
\newtheorem{lemma}[theorem]{Lemma}
\newtheorem{corollary}[theorem]{Corollary}
\theoremstyle{definition}

\theoremstyle{remark}
\newtheorem{remark}[theorem]{Remark}

\title{Automorphisms of the fixed point vertex operator algebra $(V^\natural)^{\mathbb M}$}

\author{Zhiguang Cui}
\address{School of Mathematics, Sichuan University, Chengdu 610065, China}
\email{zgcui@scu.edu.cn}

\author{Chongying Dong}
\address{Department of Mathematics, University of California, Santa Cruz, CA 95064}
\email{dong@ucsc.edu}

\author{Binghui Li}
\address{School of Mathematics, Sichuan University, Chengdu 610065, China}
\email{2024322010028@stu.scu.edu.cn}

\author{Li Ren}
\address{School of Mathematics, Sichuan University, Chengdu 610065, China}
\email{RenL@scu.edu.cn}

\begin{document}
\begin{abstract}
We prove that the automorphism group of the fixed point vertex operator
algebra $(V^\natural)^{\mathbb M}$ is trivial. For the two factors of the
$3C$-normalizer $S_3\times\mathrm{Th}$ in $\mathbb M$, we prove that
$\operatorname{Aut}((V^\natural)^{S_3})\cong\mathrm{Th}$ and
$\operatorname{Aut}((V^\natural)^{\mathrm{Th}})\cong S_3$.
These results follow from a general theorem on lifting isomorphisms of
fixed point subalgebras.
\end{abstract}
\maketitle

\section{Introduction}

Let $V=V^\natural$ be the moonshine vertex operator algebra constructed
in \cite{FLM}. Its full automorphism group is the Monster group
$\mathbb{M}$ \cite{FLM}, see also \cite{Gr,Ti}. For a subgroup $G$ of
$\mathbb{M}$, let
\[
 V^G=\{v\in V\mid gv=v\text{ for all }g\in G\}
\]
be the fixed point vertex operator subalgebra of $V$. Our two main
results are the following.

\begin{theorem}\label{main}
We have $\operatorname{Aut}(V^{\mathbb{M}})=\{1\}$.
\end{theorem}

\begin{theorem}\label{recover}
Let $X$ be a simple vertex operator algebra and $K$ a
nontrivial finite automorphism group of $X$. Then any isomorphism
$f\colon V^{\mathbb{M}}\to X^K$ extends to an isomorphism $t\colon V\to X$.
Moreover, if $V^{\mathbb{M}}$ and $X^K$ are isomorphic, then
\[
                  K=\operatorname{Aut}(X)\cong\mathbb{M}.
\]
\end{theorem}

In Theorem~\ref{recover} we do not assume that $X$ is rational or
holomorphic.

Let $V$ now be a strongly rational holomorphic vertex operator algebra
and $G$ a finite automorphism group of $V$. By
\cite[Theorem~6.9]{DJX}, the restriction map from $N_{\operatorname{Aut}(V)}(G)$
to $\operatorname{Aut}(V^G)$ has kernel $G$. We are interested in the
surjectivity of this map. For cyclic orbifolds of lattice vertex
operator algebras the restriction map need not be surjective \cite{LS}.

Recall from \cite[Corollary~2.5]{DLM1} that
\[
             V=\bigoplus_{\lambda\in\Lambda}W_\lambda\otimes V_\lambda
\]
as a $\mathbb{C}[G]\otimes V^G$-module, where $\Lambda$ is the set of
irreducible characters of $G$, $W_\lambda$ is the irreducible $G$-module
with character $\lambda$ and $V_\lambda=\operatorname{Hom}_G(W_\lambda,V)$.
The $V_\lambda$ are inequivalent irreducible $V^G$-modules.

Let $\sigma\in\operatorname{Aut}(V^G)$. For a $V^G$-module $M$ denote by
$M\circ\sigma$ the $V^G$-module with vertex operator
$Y_{M\circ\sigma}(u,z)=Y_M(\sigma u,z)$ for $u\in V^G$. By
Theorem~\ref{alglift}, $\sigma$ extends to an automorphism of $V$ if and
only if for each $\lambda\in\Lambda$, $V_\lambda\circ\sigma$ is
isomorphic to some $V_\mu$. Thus we need to distinguish the $V_\lambda$
from the other irreducible $V^G$-modules.

Let $[\alpha]\in H^3(G,\mathbb{C}^\times)$ be the associator class of the
action of $G$ on $V$ as in \cite[\S3.2]{DRW}. We recall its definition
in Section~\ref{alg}. For a subgroup $N$ of $G$, denote by $[\alpha]|_N$
the restriction of $[\alpha]$ to $N$. We assume that the action of $G$ on
$V$ satisfies the following condition.
\begin{equation}\label{weakcondition}
 N\trianglelefteq G,\quad [N,N]=1,\quad [\alpha]|_N=0
       \quad\Longrightarrow\quad N=1.
\end{equation}
This condition holds if $G$ has no nontrivial abelian normal subgroup. In
particular, it holds for any nonabelian finite simple group.
Under this assumption we prove in Proposition~\ref{integralweights} that
an irreducible $V^G$-module $M$ is isomorphic to some $V_\lambda$ if and
only if the conformal weights of $M$ and of all the irreducible
$V^G$-modules occurring in $M\boxtimes M$ are integers. Since every
automorphism of $V^G$ preserves conformal weights and fusion rules,
the restriction map is surjective. Taking $V=V^\natural$ and
$G=\mathbb{M}=\operatorname{Aut}(V)$ gives Theorem~\ref{main}.

For the extension of an isomorphism we have the following result.

\begin{theorem}\label{general}
Let $V$ be a strongly rational holomorphic vertex operator algebra and
let $G,H$ be finite automorphism groups of $V$. Assume that the action
of $G$ on $V$ satisfies \eqref{weakcondition}. Denote by
$\operatorname{Iso}(V^G,V^H)$ the set of isomorphisms from $V^G$ to $V^H$.
Then we have a bijection
\begin{equation}\label{transporter}
  \{sG\mid s\in\operatorname{Aut}(V),\ sGs^{-1}=H\}
  \longrightarrow \operatorname{Iso}(V^G,V^H),\qquad sG\longmapsto s|_{V^G}.
\end{equation}
In particular, $V^G$ and $V^H$ are isomorphic if and only if $G$ and $H$
are conjugate in $\operatorname{Aut}(V)$. Moreover, we have an exact sequence
\begin{equation}\label{normalizer}
 1\longrightarrow G\longrightarrow N_{\operatorname{Aut}(V)}(G)
   \longrightarrow\operatorname{Aut}(V^G)\longrightarrow 1,
\end{equation}
where $N_{\operatorname{Aut}(V)}(G)\to\operatorname{Aut}(V^G)$ is the restriction map.
\end{theorem}

Suppose that $G$ is a direct product of nonabelian finite simple groups
$G_j$ with $H^2(G_j,\mathbb{C}^\times)=0$ for all $j$. If $[\alpha]=0$,
\eqref{normalizer} was obtained in \cite[Proposition~3.1]{DRW} using
\cite[Corollary~7.8]{NR}. For such a direct product, \eqref{weakcondition}
holds since the projection of an abelian normal subgroup onto each
factor is trivial. Thus neither assumption on the cohomology is needed
for \eqref{normalizer} in this case.

The following result generalizes Theorem~\ref{recover}.

\begin{theorem}\label{reconstruction}
Let $V$ be a strongly rational holomorphic vertex operator algebra and
$G$ a finite automorphism group of $V$. Assume that the action of $G$ on
$V$ satisfies \eqref{weakcondition}.
Let $X$ be a simple vertex operator algebra and $K$ a
finite automorphism group of $X$. If $f\colon V^G\to X^K$ is an
isomorphism, then there is a unique normal subgroup $H$ of $G$ for
which $f$ extends to an isomorphism $t\colon V^H\to X$. Moreover,
\[
                  t(G/H)t^{-1}=K,
\]
where $G/H$ acts on $V^H$ by restriction.
\end{theorem}

In particular, if $G$ is a nonabelian finite simple group and $K\ne1$,
then $H=1$, $X\cong V$ and $K\cong G$. If $X$ is a strongly rational
holomorphic vertex operator algebra, then $f$ extends to an isomorphism
from $V$ to $X$ by Corollary~\ref{hololift}.

We also prove that the image of the restriction map has finite index
in $\operatorname{Aut}(V^G)$ whenever $V$ is simple of CFT type and $V^G$
is strongly rational. In particular, if $\operatorname{Aut}(V)$ is finite,
then $\operatorname{Aut}(V^G)$ is finite. Applying these results to the
moonshine vertex operator algebra gives the following corollaries.

\begin{corollary}\label{moonshine}
Let $V=V^\natural$ and $G,H\leq\mathbb{M}$. Then $\operatorname{Aut}(V^G)$
is finite. If the action of $G$ satisfies \eqref{weakcondition}, then
every isomorphism from $V^G$ to $V^H$ is the restriction of an element
of $\mathbb{M}$. In this case $V^G\cong V^H$ if and only if $G$ and $H$
are conjugate in $\mathbb{M}$, and
$\operatorname{Aut}(V^G)\cong N_{\mathbb{M}}(G)/G$.
\end{corollary}

The following example shows why we consider \eqref{weakcondition}.
Let $g$ be an element of the Monster in the conjugacy class $3C$. Then
$N_{\mathbb{M}}(\langle g\rangle)=S_3\times\mathrm{Th}$, where
$\mathrm{Th}$ is the Thompson sporadic simple group
\cite[Proposition~2.3 and Table~2]{DLPP}.

\begin{corollary}\label{thompson}
For the two direct factors of $N_{\mathbb{M}}(\langle g\rangle)$ we have
\[
 \operatorname{Aut}((V^\natural)^{S_3})\cong\mathrm{Th},\qquad
 \operatorname{Aut}((V^\natural)^{\mathrm{Th}})\cong S_3.
\]
\end{corollary}

Let $V$ be a strongly rational holomorphic vertex operator algebra and
$G$ a finite automorphism group of $V$. Then $V^G$ is strongly rational
\cite[Theorem~1.4]{Rie}, \cite[Theorem~2.1]{DRW}. See also \cite{Mi},
\cite[Corollary~5.25]{CM} for solvable $G$ and
\cite[Corollary~4.23]{McR2} when $V^G$ is $C_2$-cofinite.
Thus the category $\mathcal{C}_{V^G}$ of ordinary $V^G$-modules is a
modular tensor category \cite[Theorem~4.6]{Hua}. The $V_\lambda$
generate a fusion subcategory $\mathcal{E}_{V^G}$ of $\mathcal{C}_{V^G}$
braided equivalent to $\operatorname{Rep}(G)$ \cite[Theorem~2.11]{Ki},
\cite[Corollary~4.8]{McR}.

If $G$ is abelian, $V$ is a simple current extension of $V^G$.
For the lifting of automorphisms in this case see
\cite[Theorem~2.1 and Corollary~2.2]{Sh}. For $V=V^\natural$ and
$G=\mathbb{M}$, the only simple current among the $V_\lambda$ is
$V^{\mathbb{M}}$, since the trivial representation is the only
one-dimensional representation of $\mathbb{M}$.

The proofs of Theorems~\ref{general} and~\ref{reconstruction} use a
result on symmetric fusion subcategories proved in Section~\ref{cat}.
Under \eqref{weakcondition}, every symmetric fusion subcategory of
$\mathcal{C}_{V^G}$ is contained in $\mathcal{E}_{V^G}$. In particular,
$\mathcal{E}_{V^G}$ is the unique Lagrangian subcategory of
$\mathcal{C}_{V^G}$. In Section~\ref{ext} we study extensions of $V^G$.
We prove Theorems~\ref{general} and~\ref{reconstruction} in
Section~\ref{alg} and apply them to the moonshine module in
Section~\ref{voa}.

\section{Symmetric fusion subcategories}\label{cat}

Let $V$ be a strongly rational holomorphic vertex operator algebra
and $G$ a finite automorphism group of $V$. The irreducible $V^G$-modules
occurring in $V$ generate a symmetric fusion subcategory of
$\mathcal{C}_{V^G}$ equivalent to $\operatorname{Rep}(G)$. In Theorem~\ref{reconstruction}
the irreducible $X^K$-modules occurring in $X$ give a second symmetric
fusion subcategory of $\mathcal{C}_{V^G}$ via the isomorphism $f$ from
$V^G$ to $X^K$. We shall see that under \eqref{weakcondition} the second
subcategory is contained in the first. Thus every irreducible
$V^G$-module occurring in $X\circ f$ occurs in $V$.

We use the notation of \cite[\S3]{DNR}. Let $\mathcal{C}$ be a
braided fusion category with tensor product $\boxtimes$, braiding
$c$ and unit object $\mathbf{1}_{\mathcal{C}}$. Let $Y'$ be the left dual of $Y\in\mathcal{C}$.
The object $Y$ is invertible if
$Y\boxtimes Y'\cong\mathbf{1}_{\mathcal{C}}$.
We assume that a fusion subcategory $\mathcal{D}$ of $\mathcal{C}$ is a full
subcategory of $\mathcal{C}$ such that if $Y\in\mathcal{D}$ and $Z$ is isomorphic to a direct
summand of $Y$ in $\mathcal{C}$, then $Z\in\mathcal{D}$. In particular, $\mathcal{D}$ is
determined by its simple objects.
We denote by $\operatorname{Vec}$ the category of finite dimensional vector spaces.
By abuse of notation, we also denote by $\operatorname{Vec}$ the fusion subcategory
of $\mathcal{C}$ consisting of the objects which are isomorphic to a finite
direct sum of copies of $\mathbf{1}_{\mathcal{C}}$.
For a fusion subcategory $\mathcal{D}$ of $\mathcal{C}$ we denote by
$C_{\mathcal{C}}(\mathcal{D})$ its Müger centralizer in $\mathcal{C}$
\cite[Definition~2.6]{Mu}. Thus
$Y\in C_{\mathcal{C}}(\mathcal{D})$ if and only if
$
  c_{Z,Y}\circ c_{Y,Z}=\operatorname{id}_{Y\boxtimes Z}$  for all $Z\in\mathcal{D}.$

The fusion subcategory $\mathcal{D}$ is said to be symmetric if
$\mathcal{D}\subseteq C_{\mathcal{C}}(\mathcal{D})$, and $\mathcal{C}$ is said to be
nondegenerate if $C_{\mathcal{C}}(\mathcal{C})=\operatorname{Vec}$.
Throughout this section we assume that $\mathcal{C}$ is nondegenerate.
We denote by $\operatorname{FPdim}$ the Frobenius-Perron dimension.
Since $\mathcal{C}$ is nondegenerate, \cite[Theorem~3.14]{DGNO} gives
\begin{equation}\label{central}
       \operatorname{FPdim}(\mathcal{D})\operatorname{FPdim}(C_{\mathcal{C}}(\mathcal{D}))=\operatorname{FPdim}(\mathcal{C})
\end{equation}
for any fusion subcategory $\mathcal{D}$ of $\mathcal{C}$,
cf.\ \cite[Theorem~3.2]{Mu}.

Recall that a fusion subcategory $\mathcal{E}$ of $\mathcal{C}$ is Tannakian if it is
braided equivalent to the symmetric fusion category $\operatorname{Rep}(G)$ of finite
dimensional representations of a finite group $G$
\cite[Definition~2.47]{DGNO}.
If $\mathcal{E}$ is Tannakian and $C_{\mathcal{C}}(\mathcal{E})=\mathcal{E}$, then $\mathcal{E}$ is called
a Lagrangian subcategory of $\mathcal{C}$ \cite[Definition~4.57]{DGNO}. Let $\mathcal{E}$ be braided equivalent to
$\operatorname{Rep}(G)$. Then $\mathcal{E}$ is symmetric and $\operatorname{FPdim}(\mathcal{E})=|G|$.
By \eqref{central}, the condition $C_{\mathcal{C}}(\mathcal{E})=\mathcal{E}$ is equivalent to
$\operatorname{FPdim}(\mathcal{C})=|G|^2$.

Let $\mathcal{E}$ be a Lagrangian subcategory of $\mathcal{C}$ braided
equivalent to $\operatorname{Rep}(G)$. We recall from
\cite[Remark~4.65 and Theorem~4.66]{DGNO} that for some $3$-cocycle
$\alpha$ of $G$ with values in $\mathbb{C}^\times$ there is a braided
tensor equivalence
\begin{equation}\label{centermodel}
     \mathcal{C}\simeq\mathcal{Z}(\operatorname{Vec}_G^\alpha)
\end{equation}
under which $\mathcal{E}$ consists of the objects concentrated in degree
$1$. Here $\operatorname{Vec}_G^\alpha$ is the category of finite
dimensional $G$-graded vector spaces with associativity isomorphism
given by $\alpha$, and $\mathcal{Z}$ denotes the center. Indeed, we take
as fiber functor on $\mathcal{E}$ the composition of the given equivalence
with the forgetful functor on $\operatorname{Rep}(G)$. It follows from \cite[Remark~2.44]{DGNO} that the group of the
pointed fusion category in \cite[Theorem~4.66]{DGNO} is then isomorphic
to $G$.

We use the convention that the half-braiding of an object $Y$ of the
center is an isomorphism $c_{Y,W}\colon Y\otimes W\to W\otimes Y$ natural
in $W\in\operatorname{Vec}_G^\alpha$. The opposite convention in
\cite[\S2.9]{DGNO} is equivalent to reversing the braiding. This does not
change the centralizer of any fusion subcategory or the braiding on a
symmetric subcategory. Therefore, we can apply 
\cite[Theorem~4.66]{DGNO} to $\mathcal{C}$ with the reverse braiding.

\begin{lemma}\label{unique}
Assume that $G$ and the class $[\alpha]$ in \eqref{centermodel} satisfy
\eqref{weakcondition}. Then any symmetric fusion
subcategory $\mathcal{F}$ of $\mathcal{C}$ is contained in $\mathcal{E}$.
In particular, $\mathcal{E}$ is the unique Lagrangian subcategory of
$\mathcal{C}$.
\end{lemma}

\begin{proof}
We use \eqref{centermodel}. For $Y\in\mathcal{C}$ write
$Y=\bigoplus_{g\in G}Y_g$ as a $G$-graded vector space. Set
\[
 N=\{g\in G\mid Y_g\ne0\text{ for some }Y\in\mathcal{F}\}.
\]
Clearly $1\in N$. Since $Y_g\otimes Z_h$ is a subspace of
$(Y\otimes Z)_{gh}$ and $\mathcal{F}$ is closed under tensor products,
$N$ is closed under multiplication. Thus $N$ is a subgroup as $G$ is
finite.

For $h\in G$ let $e(h)$ be the one-dimensional vector space of degree
$h$. Since $c_{Y,e(h)}$ preserves the degree, it maps the homogeneous
subspace of degree $gh$ onto the homogeneous subspace of the same degree.
That is,
\[
 c_{Y,e(h)}(Y_g\otimes e(h))=e(h)\otimes Y_{h^{-1}gh}.
\]
Thus $N$ is normal in $G$.

Let $g,h\in N$ and take $Y,Z\in\mathcal{F}$ with $Y_g\ne0$ and
$Z_h\ne0$. As $Z_h$ is a direct sum of copies of $e(h)$, naturality
with respect to the inclusion $Z_h\to Z$ in $\operatorname{Vec}_G^\alpha$
gives
\[
 c_{Y,Z}(Y_g\otimes Z_h)=Z_h\otimes Y_{h^{-1}gh}.
\]
Applying the same argument to $c_{Z,Y}$ and using the symmetry of
$\mathcal{F}$, we obtain
\[
 Y_g\otimes Z_h=(c_{Z,Y}\circ c_{Y,Z})(Y_g\otimes Z_h)
                \subseteq Y_{h^{-1}gh}\otimes Z.
\]
Since $Y_g\otimes Z_h\ne0$, we have $g=h^{-1}gh$. Thus $N$ is an
abelian normal subgroup of $G$. If $G$ has no nontrivial abelian normal
subgroup, then $N=1$. In general we prove that $[\alpha]|_N=0$.

The $N$-graded vector spaces form a fusion subcategory
$\operatorname{Vec}_N^\alpha$ of $\operatorname{Vec}_G^\alpha$ whose
associativity isomorphism is given by the restriction of $\alpha$ to $N$.
Let $F$ be the restriction to $\mathcal{F}$ of the forgetful functor from
$\mathcal{Z}(\operatorname{Vec}_G^\alpha)$ to $\operatorname{Vec}_G^\alpha$.
Since the inclusion of $\mathcal{F}$ in
$\mathcal{Z}(\operatorname{Vec}_G^\alpha)$ is a braided tensor functor,
$F$ is a central functor in the sense of \cite[Definition~2.4]{DMNO}. By
the definition of $N$, the smallest fusion subcategory of
$\operatorname{Vec}_G^\alpha$ containing $F(\mathcal{F})$ is
$\operatorname{Vec}_N^\alpha$. Recall that an algebra in a braided
fusion category is \'etale if it is commutative and separable, and that
an \'etale algebra $A$ is connected if the unit object occurs in $A$
with multiplicity one \cite[Definition~3.1]{DMNO}. By
\cite[Lemma~3.5]{DMNO}, there is a connected \'etale algebra $A$ in
$\mathcal{F}$ such that the category $\mathcal{F}_A$ of right
$A$-modules in $\mathcal{F}$ is tensor equivalent to
$\operatorname{Vec}_N^\alpha$.

By \cite[Corollaire~0.8]{De}, \cite[\S2.12]{DGNO}, $\mathcal{F}$ is braided
equivalent to $\operatorname{Rep}(K,z)$ for a finite group $K$ and a
central element $z$ of $K$ with $z^2=1$. Here $\operatorname{Rep}(K,z)$ is
the fusion category $\operatorname{Rep}(K)$ with the braiding
$x\otimes y\mapsto(-1)^{ij}y\otimes x$ for $zx=(-1)^ix$ and $zy=(-1)^jy$.
Thus $A$ is a finite dimensional associative algebra on which $K$ acts by
automorphisms. The image of $A$ under the forgetful functor from
$\operatorname{Rep}(K)$ to $\operatorname{Vec}$ is separable
\cite[Remark~2.6]{DMNO} and hence semisimple
\cite[Proposition~2.7]{DMNO}. Let $a\in A$ with $za=-a$. Since $A$ is
commutative in $\operatorname{Rep}(K,z)$, we have $a^2=-a^2$ and
$ba=\pm ab$ for $b\in A$ with $zb=\pm b$. Thus $a^2=0$ and $(Aa)^2=0$.
Since $A$ is semisimple, $a=0$. That is, $z$ acts trivially on $A$. The
braiding of $A$ with any object of $\operatorname{Rep}(K,z)$ is then the
usual one, so $\mathcal{F}_A$ is the category of $A$-modules in
$\operatorname{Rep}(K)$. Moreover, $A$ is the algebra of functions on a
finite set on which $K$ acts, and this action is transitive as $A$ is
connected. Hence $A$ is isomorphic to the algebra of functions on $K/L$
for a subgroup $L$ of $K$, and $\mathcal{F}_A$ is tensor equivalent to
$\operatorname{Rep}(L)$ by \cite[Theorem~2.1]{KO}; see also
\cite[Remark~3.23]{DMNO}.

It follows that there is a tensor functor $\Phi$ from
$\operatorname{Vec}_N^\alpha$ to $\operatorname{Vec}$. For $g\in N$ the
vector space $\Phi(e(g))$ is one-dimensional. Fix a nonzero vector in
each $\Phi(e(g))$. Then the isomorphisms from
$\Phi(e(g))\otimes\Phi(e(h))$ to $\Phi(e(g)\otimes e(h))$ are given by
nonzero numbers $\psi(g,h)$. Since $\Phi$ preserves the associativity
isomorphisms, the restriction of $\alpha$ to $N$ is the coboundary of
$\psi$ or of $\psi^{-1}$. Thus $[\alpha]|_N=0$.

By \eqref{weakcondition}, $N=1$. It follows that
$\mathcal{F}\subseteq\mathcal{E}$. If $\mathcal{F}$ is Lagrangian, then
\[
 \mathcal{E}=C_{\mathcal{C}}(\mathcal{E})\subseteq
 C_{\mathcal{C}}(\mathcal{F})=\mathcal{F}.
\]
This proves the lemma.
\end{proof}

If $G$ has no nontrivial abelian normal subgroup, the first assertion
also follows from \cite[Theorem~1.2 and Proposition~6.5]{NNW}. The
uniqueness of the Lagrangian subcategory also follows from the
classification of the Lagrangian subcategories of the twisted double of
$G$ in \cite[Theorem~1.2]{NN}.
For the case $[\alpha]=0$ see also \cite[Corollary~7.8 and
Remark~7.10]{NR}.

\section{Extensions of the fixed point subalgebra}\label{ext}

Throughout this section, let $V$ be a simple vertex operator algebra and
$G$ a finite automorphism group of $V$. We first consider the
vertex operator subalgebras of $V$ containing $V^G$. By \cite{DM} and
\cite[Theorem~1]{HMT},
the map $H\mapsto V^H$ is a bijection from the set of subgroups
of $G$ to the set of vertex operator subalgebras of $V$ containing $V^G$;
see also \cite[Theorem~5.6]{DRY}.
The following result gives the homomorphisms between
these subalgebras which are the identity on $V^G$.

\begin{proposition}\label{emb}
Let $H,K\leq G$. The map $sH\mapsto s|_{V^H}$ is a bijection from
$\{sH\mid s\in G,\ K\leq sHs^{-1}\}$ to the set
of homomorphisms $f\colon V^H\to V^K$ of vertex operator algebras such
that $f|_{V^G}=\operatorname{id}_{V^G}$. The homomorphism $s|_{V^H}$ is an isomorphism
onto $V^K$ if and only if $K=sHs^{-1}$.
\end{proposition}

\begin{proof}
By \cite[Corollary~2.5]{DLM1},
\[
               V\cong\bigoplus_{\lambda\in\Lambda}W_\lambda\otimes V_\lambda
\]
as a $\mathbb{C}[G]\otimes V^G$-module; see \cite[Theorems~2 and~3]{DM} for
the case that $G$ is solvable. See also \cite[Theorem~5.5]{DRY}.
Here $\Lambda$ is the set of irreducible
characters of $G$, $W_\lambda$ is the irreducible $G$-module with
character $\lambda$ and $V_\lambda=\operatorname{Hom}_G(W_\lambda,V)$ is the
multiplicity space. Moreover, the $V_\lambda$ are nonzero irreducible
$V^G$-modules and $V_\lambda$, $V_\mu$ are inequivalent for $\lambda\ne\mu$.
Let $\operatorname{End}_{V^G}(V)$ be the algebra of $V^G$-module homomorphisms from $V$
to $V$. Since $\mathbb{C}[G]$ is a semisimple associative algebra, by Schur's
lemma the action of $G$ on $V$ gives isomorphisms
\[
 \mathbb{C}[G]\cong\bigoplus_{\lambda\in\Lambda}\operatorname{End}W_\lambda
            \cong\operatorname{End}_{V^G}(V).
\]
In particular, the elements of $G$ are linearly
independent in $\operatorname{End}V$.

Let $f\colon V^H\to V^K$ be a homomorphism of vertex operator algebras
such that $f|_{V^G}=\operatorname{id}_{V^G}$. Then $f(u_nv)=u_nfv$ for $u\in V^G$, $v\in V^H$
and $n\in\mathbb Z$. That is, $f$ is a homomorphism of $V^G$-modules. Let
\[
       p=\frac{1}{|H|}\sum_{h\in H}h
\]
be the projection of $V$ onto $V^H$. Since $p$ is a $V^G$-module
homomorphism, we have $f\circ p\in\operatorname{End}_{V^G}(V)$. Thus
\[
       f(pw)=\sum_{g\in G}a_g gw\qquad(w\in V)
\]
for some $a_g\in\mathbb{C}$.
Since $f\mathbf{1}=\mathbf{1}$, $a_g\ne0$ for some $g$.
For $v\in V^H$ and $w\in V$ we have $pY(v,z)w=Y(v,z)pw$ and hence
\begin{align*}
 \sum_{g\in G}a_g Y(gv,z)gw
   =f\big(pY(v,z)w\big)
   =f\big(Y(v,z)pw\big)
   =\sum_{g\in G}a_g Y(fv,z)gw.
\end{align*}
Since $V$ is simple, the linear map
$V\otimes V\to V((z))$ given by $u\otimes x\mapsto Y(u,z)x$ is
injective by \cite[Lemma~3.1]{DM}. Thus
\[
              \sum_{g\in G}a_g(gv-fv)\otimes gw=0\qquad(w\in V).
\]
Applying a linear functional on $V$ to the first factor and using
the linear independence of the elements of $G$, we obtain
$a_g(gv-fv)=0$ for all $g\in G$. Taking $s\in G$ with $a_s\ne0$ gives
$fv=sv$ for all $v\in V^H$. That is, $f=s|_{V^H}$.

Let $s,t\in G$. Since the elements of $G$ are linearly
independent, we have $t|_{V^H}=\operatorname{id}_{V^H}$ if and only if $tp=p$ on $V$,
that is, $t\in H$. Hence $s|_{V^H}=t|_{V^H}$ if and only if $sH=tH$.
Thus the map $sH\mapsto s|_{V^H}$ is well-defined and injective.
Moreover, $sV^H=V^{sHs^{-1}}$. For $k\in K$ we have $ks|_{V^H}=s|_{V^H}$ if
and only if $s^{-1}ks\in H$. Hence $sV^H\subseteq V^K$ if and only if
$K\leq sHs^{-1}$. In this case $s|_{V^H}$ is a homomorphism from $V^H$ to
$V^K$ which is the identity on $V^G$. This proves the first assertion.
Similarly, $s^{-1}V^K\subseteq V^H$ if and only if $sHs^{-1}\leq K$.
This proves the last assertion.
\end{proof}

Taking $H=K=1$ in Proposition~\ref{emb} gives
\begin{equation}\label{kernel}
             \{t\in\operatorname{Aut}(V)\mid t|_{V^G}=\operatorname{id}_{V^G}\}=G.
\end{equation}
This is also \cite[Theorem~6.9]{DJX}.
For $H=K$ the map $sH\mapsto s|_{V^H}$ is an isomorphism from $N_G(H)/H$
to the group of automorphisms of $V^H$ acting trivially on $V^G$.
Here $N_G(H)$ is the normalizer of $H$ in $G$.

A vertex operator algebra $X$ is of CFT type if
$X=\bigoplus_{n\geq0}X_n$ and $X_0=\mathbb{C}\mathbf{1}$ \cite{DLMM}.
It is rational if every admissible module is
completely reducible \cite{DLM2}. It is said to be strongly rational if it
is simple, rational, $C_2$-cofinite \cite{Z}, of CFT type and isomorphic to
its contragredient module \cite{FHL}, cf.\ \cite[\S3]{DM2}. A vertex
operator algebra $X$ is called holomorphic if $X$ is rational and $X$ is the
only irreducible $X$-module up to isomorphism \cite[\S10]{DLM3}.

We now assume that $V$ is of CFT type and $V^G$ is strongly rational.
The category $\mathcal{C}_{V^G}$ of ordinary $V^G$-modules with tensor
product $\boxtimes$ \cite{HL1,HL2} is modular \cite[Theorem~4.6 and
Remark~4.7]{Hua} and hence nondegenerate \cite[Proposition~3.7]{DGNO}.
Following \cite[\S6]{DNR}, we denote by $\mathcal{E}_{V^G}$ the full
subcategory consisting of finite direct sums of irreducible $V^G$-modules
occurring in $V$. By \cite[\S3.2 and Corollary~4.8]{McR}, see also
\cite[Theorem~2.11]{Ki}, $\mathcal{E}_{V^G}$ is a fusion subcategory of
$\mathcal{C}_{V^G}$ and we have a braided tensor equivalence
\begin{equation}\label{functor}
 F^{V,G}\colon\operatorname{Rep}(G)\longrightarrow\mathcal{E}_{V^G},\qquad
 M\longmapsto\operatorname{Hom}_G(M^*,V).
\end{equation}
Here $M^*$ is the dual of $M$ and we identify
$\operatorname{Hom}_G(M^*,V)$ with $(M\otimes V)^G$. We take the
grading group in \cite{McR} to be trivial.

We shall determine the simple extensions of $V^G$ in $\mathcal{E}_{V^G}$.
By an extension of $V^G$ we mean a vertex operator algebra $X$ with an
embedding $\eta\colon V^G\to X$ of vertex operator algebras. Since
$\eta(\omega_{V^G})=\omega_X$, $X$ is an ordinary $V^G$-module with
vertex operator $Y_X(\eta(u),z)$ for $u\in V^G$. By
\cite[Theorem~3.2 and Remark~3.3]{HKL}, \cite[Theorem~3.42]{CKM},
$X$ is a commutative associative algebra in $\mathcal{C}_{V^G}$ with
unit $\eta$ and product $\mu_X\colon X\boxtimes X\to X$ corresponding
to the intertwining operator $Y_X$ \cite[Proposition~12.3]{HL2}.

Let $(X_i,\eta_i)$, $i=1,2$, be extensions of $V^G$. A $V^G$-module
isomorphism $t\colon X_1\to X_2$ is an algebra isomorphism if and only if
\begin{equation}\label{twocond}
     t\circ\eta_1=\eta_2,\qquad
     t\circ\mu_{X_1}=\mu_{X_2}\circ(t\boxtimes t).
\end{equation}
By the universal property of the tensor product, the second equality is
equivalent to $tY_{X_1}(v,z)w=Y_{X_2}(tv,z)tw$ for $v,w\in X_1$.
Since the first equality identifies the vacuum and conformal vectors,
the algebra isomorphisms are precisely the vertex operator algebra
isomorphisms $t$ satisfying $t\circ\eta_1=\eta_2$.

For a finite $G$-set $S$, the dual $\mathbb{C}[S]^*$ of the permutation
module is the algebra of functions on $S$ with pointwise multiplication
and $(ga)(x)=a(g^{-1}x)$. In particular, $\mathbb{C}[G]^*$ is the regular
algebra in $\operatorname{Rep}(G)$ \cite[Example~2.8]{DMNO}. For $H\leq G$,
$G/H$ denotes the $G$-set of left cosets of $H$.

\begin{lemma}\label{cosets}
Let $H\leq G$ and let $V^G\to V^H$ be the inclusion. Then
$V^H\cong F^{V,G}(\mathbb{C}[G/H]^*)$ as algebras in $\mathcal{C}_{V^G}$.
In particular,
\[
        V\cong F^{V,G}(\mathbb{C}[G]^*),\qquad \operatorname{FPdim}(V^H)=[G:H].
\]
\end{lemma}

\begin{proof}
The vertex operator algebra $V^H$ is simple by \cite[Theorem~4.4]{DM}
applied to $H$. By \eqref{functor},
\[
 F^{V,G}(\mathbb{C}[G/H]^*)=\operatorname{Hom}_G(\mathbb{C}[G/H],V).
\]
For $v\in V^H$ let $f_v\in\operatorname{Hom}_G(\mathbb{C}[G/H],V)$ be given by
$f_v(xH)=xv$ for $x\in G$. By \cite[Theorem~6.4]{DNR}, the map
$v\mapsto f_v$ is an isomorphism of algebras from $V^H$ to
$F^{V,G}(\mathbb{C}[G/H]^*)$; see also \cite[Theorem~2.15]{Ki} for $H=1$.
In the proof of \cite[Theorem~6.4]{DNR} only the braided tensor
equivalence \eqref{functor} and the product of $F^{V,G}(B)$ given in
\cite[(3.2) and \S4.2]{McR} are used, where $B$ is a commutative associative
algebra in $\operatorname{Rep}(G)$. In particular, the assumption in
\cite[\S5]{DNR} on the conformal weights of the irreducible $g$-twisted
$V$-modules \cite{DLM3} for $g\in G$ is not used.
Since $\mathcal{E}_{V^G}$ is a fusion subcategory of
$\mathcal{C}_{V^G}$ and $F^{V,G}$ is a braided tensor equivalence, we have
$\operatorname{FPdim}(F^{V,G}(M))=\dim M$ for $M\in\operatorname{Rep}(G)$.
Taking $M=\mathbb{C}[G/H]^*$ gives $\operatorname{FPdim}(V^H)=[G:H]$.
For $H=1$ we obtain $V\cong F^{V,G}(\mathbb{C}[G]^*)$.
\end{proof}

The following result is an analogue of \cite[Theorem~2.2]{KO} for
extensions of $V^G$, cf.\ \cite[Remark~6.5]{DNR}.

\begin{proposition}\label{overU}
Let $(X,\eta)$ be an extension of $V^G$. Assume that $X$ is simple
and $X\in\mathcal{E}_{V^G}$ as a $V^G$-module. Then there is a subgroup $H$ of
$G$ and an isomorphism $t\colon V^H\to X$ of vertex operator algebras
such that $t|_{V^G}=\eta$. The conjugacy class of $H$ in $G$ is uniquely
determined by $(X,\eta)$ and $\operatorname{FPdim}(X)=[G:H]$.
In particular, if $\operatorname{FPdim}(X)=|G|$, then $H=1$. This holds
if $X\cong V$ as $V^G$-modules.
\end{proposition}

\begin{proof}
Since $X\in\mathcal{E}_{V^G}$ and $\mathcal{E}_{V^G}$ is a fusion subcategory of
$\mathcal{C}_{V^G}$, $\mu_X$ and $\eta$ are morphisms in $\mathcal{E}_{V^G}$.
Since $F^{V,G}$ is a braided tensor equivalence, we have
$X\cong F^{V,G}(B)$ as algebras for a commutative associative algebra $B$
in $\operatorname{Rep}(G)$. That is, $B$ is a finite dimensional
commutative associative algebra with identity and $G$ acts on $B$ by
algebra automorphisms.
We identify $X$ with $F^{V,G}(B)$.

Let $I$ be an ideal of $B$ such
that $gI=I$ for all $g\in G$. Then $F^{V,G}(I)$ is a $V^G$-submodule of $X$.
Since the product $B\otimes I\to B$
factors through the inclusion $I\to B$, the restriction of $\mu_X$ to
$X\boxtimes F^{V,G}(I)$ is a morphism
\[
            X\boxtimes F^{V,G}(I)\longrightarrow F^{V,G}(I).
\]
By the universal property of the tensor product, the corresponding
intertwining operator is the restriction of $Y_X$. Thus
$Y_X(v,z)w\in F^{V,G}(I)((z))$ for $v\in X$ and $w\in F^{V,G}(I)$.
By skew symmetry \cite{FHL}, we also have
$Y_X(w,z)v=e^{zL(-1)}Y_X(v,-z)w\in F^{V,G}(I)((z))$. Hence
$F^{V,G}(I)$ is an ideal of $X$. Since $X$ is simple,
$F^{V,G}(I)=0$ or $F^{V,G}(I)=X$.
It follows that $I=0$ or $I=B$.

In particular, the radical of $B$
is zero since it is a proper ideal of $B$ and is invariant under $G$.
Thus $B$ is semisimple and $B\cong\mathbb{C}[S]^*$ as algebras in
$\operatorname{Rep}(G)$, where $S$ is the set of primitive idempotents of $B$.
For each orbit $O$ of $G$ on $S$, the ideal $\bigoplus_{s\in O}\mathbb{C} s$
of $B$ is invariant under $G$. It follows that $G$ acts transitively on $S$.
Taking $H$ to be the stabilizer of an element of $S$ we have
$S\cong G/H$ as $G$-sets.
By Lemma~\ref{cosets}, $X\cong V^H$ as algebras in $\mathcal{C}_{V^G}$.
Thus we obtain an isomorphism $t\colon V^H\to X$ of vertex operator
algebras with $t|_{V^G}=\eta$ by \eqref{twocond}. Moreover,
\[
                 \operatorname{FPdim}(X)=\operatorname{FPdim}(V^H)=[G:H].
\]

Let $K\leq G$ and let $t'\colon V^K\to X$ be an isomorphism of vertex
operator algebras such that $t'|_{V^G}=\eta$. Then $t^{-1}t'\colon V^K\to V^H$
is an isomorphism and $t^{-1}t'$ is the identity on $V^G$. By
Proposition~\ref{emb}, $H=sKs^{-1}$ for some $s\in G$. Thus the conjugacy
class of $H$ in $G$ is uniquely determined by $(X,\eta)$.
If $\operatorname{FPdim}(X)=|G|$, then $[G:H]=|G|$ and $H=1$. If $X\cong V$ as
$V^G$-modules, then $\operatorname{FPdim}(X)=\operatorname{FPdim}(V)=|G|$ by Lemma~\ref{cosets}.
\end{proof}

\section{The extension of an isomorphism}\label{alg}

For $i=1,2$ let $V_i$ be a simple vertex operator algebra of CFT
type and $G_i$ a finite automorphism group of $V_i$.
Let $f\colon V_1^{G_1}\to V_2^{G_2}$ be an isomorphism. For a
$V_2^{G_2}$-module $M$, $M\circ f$ is the $V_1^{G_1}$-module
such that $M\circ f=M$ as vector spaces and
\[
           Y_{M\circ f}(u,z)=Y_M(fu,z)\qquad(u\in V_1^{G_1}).
\]

\begin{theorem}\label{alglift}
Assume that $V_1^{G_1}$ is strongly rational. Then $f$ extends to
an isomorphism $t\colon V_1\to V_2$ if and only if for any irreducible
$V_2^{G_2}$-module $M$,
\begin{equation}\label{algcriterion}
 \operatorname{Hom}_{V_2^{G_2}}(M,V_2)\ne0\quad\Longleftrightarrow\quad
 \operatorname{Hom}_{V_1^{G_1}}(M\circ f,V_1)\ne0.
\end{equation}
In this case $tG_1t^{-1}=G_2$ and the isomorphisms from $V_1$ to $V_2$
extending $f$ are exactly the elements of $tG_1$.
\end{theorem}

\begin{proof}
Since $V_1^{G_1}\cong V_2^{G_2}$, both $V_1^{G_1}$ and $V_2^{G_2}$ are
strongly rational. We regard $V_2$ as an extension of $V_1^{G_1}$
with the embedding $V_1^{G_1}\xrightarrow{f}V_2^{G_2}\subseteq V_2$. Thus the
corresponding $V_1^{G_1}$-module is $V_2\circ f$.

The functor
\[
 f^*\colon\mathcal{C}_{V_2^{G_2}}\longrightarrow\mathcal{C}_{V_1^{G_1}},\qquad
 M\longmapsto M\circ f
\]
is a braided tensor equivalence with inverse $(f^{-1})^*$; see
\cite[\S3.4]{DRW} for the case of an automorphism. Indeed, it
acts as the identity on morphisms. Since $f$ is an isomorphism, the intertwining operators of type
$\binom{W}{M\,N}$ for $V_2^{G_2}$ are those of type
$\binom{W\circ f}{M\circ f\,N\circ f}$ for $V_1^{G_1}$.  By the universal property of the tensor product we have natural isomorphisms
\[
 (M\circ f)\boxtimes_{V_1^{G_1}}(N\circ f)
       \longrightarrow (M\boxtimes_{V_2^{G_2}}N)\circ f
\]
identifying the canonical intertwining operators. The unit isomorphism
is $f\colon V_1^{G_1}\to V_2^{G_2}\circ f$. These isomorphisms preserve the
associativity and braiding isomorphisms.

If $t\colon V_1\to V_2$ extends $f$, then
$tY_{V_1}(u,z)v=Y_{V_2}(fu,z)tv$ for $u\in V_1^{G_1}$ and $v\in V_1$.
Thus $V_1\cong V_2\circ f$ as $V_1^{G_1}$-modules and \eqref{algcriterion}
holds.

Conversely, assume \eqref{algcriterion}. Since $f^*$ gives a bijection
between the equivalence classes of irreducible modules, the condition
says precisely that
\begin{equation}\label{pullback}
             f^*(\mathcal{E}_{V_2^{G_2}})=\mathcal{E}_{V_1^{G_1}}.
\end{equation}
Here $f^*(\mathcal{E}_{V_2^{G_2}})$ consists of all $V_1^{G_1}$-modules isomorphic
to $M\circ f$ for some $M\in\mathcal{E}_{V_2^{G_2}}$. In particular,
$V_2\circ f\in\mathcal{E}_{V_1^{G_1}}$. By \eqref{functor} and
Lemma~\ref{cosets},
\[
 \operatorname{FPdim}_{\mathcal{C}_{V_1^{G_1}}}(V_2\circ f)
 =|G_2|=\operatorname{FPdim}(\mathcal{E}_{V_2^{G_2}})
 =\operatorname{FPdim}(\mathcal{E}_{V_1^{G_1}})=|G_1|.
\]
By Proposition~\ref{overU} applied to the extension $(V_2,f)$ of $V_1^{G_1}$,
there is a subgroup $H$ of $G_1$ such that $[G_1:H]=|G_1|$ and $f$
extends to an isomorphism from $V_1^H$ to $V_2$. Thus $H=1$ and we have
an isomorphism $t\colon V_1\to V_2$ with $t|_{V_1^{G_1}}=f$.

Finally, $G_i$ is the pointwise stabilizer of $V_i^{G_i}$ in
$\operatorname{Aut}(V_i)$ by \eqref{kernel}. Thus $tG_1t^{-1}=G_2$.
An isomorphism $t'\colon V_1\to V_2$ extends $f$ if and only if
$t^{-1}t'$ acts trivially on $V_1^{G_1}$, that is, $t'\in tG_1$.
\end{proof}

\begin{proposition}\label{lagrangian}
Let $V$ be a strongly rational holomorphic vertex operator algebra and
let $G$ be a finite automorphism group of $V$. Then $V^G$ is strongly rational,
$\operatorname{FPdim}(\mathcal{C}_{V^G})=|G|^2$ and $\mathcal{E}_{V^G}$ is a Lagrangian
subcategory of $\mathcal{C}_{V^G}$.
\end{proposition}

\begin{proof}
By \cite[Theorem~1.4]{Rie}, \cite[Theorem~2.1]{DRW}, $V^G$ is
strongly rational and hence regular \cite[Theorem~4.5]{ABD}.
For $1\ne g\in G$, the unique irreducible $g$-twisted $V$-module has
positive conformal weight by \cite[Corollary~5.5]{DSW}. Since $V$ is
holomorphic, the only irreducible untwisted $V$-module is $V$ and
its conformal weight is zero. Thus the assumptions in \cite[\S5]{DNR}
are satisfied.

It follows from \cite[Theorem~6.3(4)]{DNR} that $\mathcal{C}_{V^G}$ is a
minimal modular extension of
$\mathcal{E}_{V^G}\simeq\operatorname{Rep}(G)$.
That is, $C_{\mathcal{C}_{V^G}}(\mathcal{E}_{V^G})=\mathcal{E}_{V^G}$.
Hence $\mathcal{E}_{V^G}$ is Lagrangian and by \eqref{central} we have
\[
 \operatorname{FPdim}(\mathcal{C}_{V^G})
 =\operatorname{FPdim}(\mathcal{E}_{V^G})^2=|G|^2.\qedhere
\]
\end{proof}

\begin{remark}\label{positive}
Under the assumptions of Proposition~\ref{lagrangian}, the conformal
weight of any irreducible $V^G$-module other than $V^G$ is positive
by \cite[Corollary~3.4]{DRX}.
\end{remark}

Let $V$ and $G$ be as in Proposition~\ref{lagrangian}. For $g\in G$,
let $V(g)$ be the unique irreducible $g$-twisted $V$-module
\cite[Theorem~10.3]{DLM3}. In particular, $V(1)=V$. We recall how the associator
class of the action of $G$ on $V$ arises from the $V(g)$.

By \cite[\S3.2]{DRW}, the category of $V$-modules in
$\mathcal{C}_{V^G}$ is faithfully $G$-graded. Its neutral component is
the category $(\mathcal{C}_{V^G})_V^0$ of local $V$-modules \cite{Pa},
\cite[Definition~1.8]{KO}. Since $V$ is holomorphic, this category is
equivalent to $\operatorname{Vec}$ by \cite[Theorem~3.65]{CKM}.
Each homogeneous component has Frobenius-Perron dimension one and has
only one simple object up to isomorphism. The simple object of degree
$g$ is $V(g)$.
Indeed, with the convention of \cite{DLM3}, if $g$ has order $n$ and
$gu=e^{-2\pi ir/n}u$, then
\[
 Y_{V(g)}(u,z)=\sum_{m\in r/n+\mathbb Z}u_m z^{-m-1}.
\]
Thus $Y_{V(g)}(u,e^{2\pi i}z)=Y_{V(g)}(gu,z)$. This is precisely the
condition for $V(g)$ to have degree $g$ in \cite[\S3.2]{DRW} by
\cite[Proposition~4.13 and Theorem~4.14]{McR2}, where $g$ in
\cite{McR2} is replaced by $g^{-1}$.

For two left $V$-modules $X$ and $Y$ in $\mathcal{C}_{V^G}$, we form
$X\boxtimes_V Y$ using the right action
\[
 r_X=\mu_X\circ c_{X,V}\colon X\boxtimes V\longrightarrow X
\]
on $X$ and the given left action on $Y$, as in \cite[\S3.2]{DRW}.
Since $V(g)$ and $V(h)$ are invertible objects of degrees $g$ and $h$,
respectively, their tensor product is irreducible of degree $gh$. Thus
\[
                     V(g)\boxtimes_V V(h)\cong V(gh).
\]

Choose isomorphisms $m_{g,h}\colon V(g)\boxtimes_V V(h)\to V(gh)$
which are the unit isomorphisms if $g=1$ or $h=1$. There are two ways
of identifying the tensor product of $V(g),V(h)$ and $V(k)$ with
$V(ghk)$. Since $V(ghk)$ is simple, the two isomorphisms differ by a
nonzero scalar. More precisely, let $a_{g,h,k}$ be the associativity
isomorphism from $(V(g)\boxtimes_V V(h))\boxtimes_V V(k)$ to
$V(g)\boxtimes_V(V(h)\boxtimes_V V(k))$. Then
\[
 m_{g,hk}(\operatorname{id}_{V(g)}\boxtimes_V m_{h,k})a_{g,h,k}
 =\alpha(g,h,k)m_{gh,k}(m_{g,h}\boxtimes_V\operatorname{id}_{V(k)})
\]
for a unique $\alpha(g,h,k)\in\mathbb C^\times$. The pentagon identity
gives the $3$-cocycle identity for $\alpha$. A different choice of the
$m_{g,h}$ changes $\alpha$ by a coboundary. The class $[\alpha]$ in
$H^3(G,\mathbb C^\times)$ is the associator class of the action.

By \cite[(3.4), (3.5)]{DRW}, we have a braided tensor equivalence
\begin{equation}\label{orbcenter}
 \mathcal{C}_{V^G}\simeq\mathcal{Z}(\operatorname{Vec}_G^\alpha)
\end{equation}
identifying $\mathcal{E}_{V^G}$ with the subcategory concentrated in
degree $1$. Moreover, for a subgroup $L$ of $G$ the category of
$V$-modules in $\mathcal{C}_{V^L}$ identifies with the sum of the
components of degrees $g\in L$. Using the same isomorphisms for
$g,h\in L$ shows that the associator class for $L$ is $[\alpha]|_L$.

By \eqref{orbcenter}, Lemma~\ref{unique} applies to $\mathcal{C}_{V^G}$
and $\mathcal{E}_{V^G}$ whenever the action of $G$ on $V$ satisfies
\eqref{weakcondition}. If $G$ has no nontrivial abelian normal subgroup,
\eqref{orbcenter} is not needed here since \eqref{weakcondition} holds for
the class in \eqref{centermodel}.

\begin{corollary}\label{hololift}
For $i=1,2$ let $V_i$ be a strongly rational holomorphic vertex operator
algebra and $G_i$ a finite automorphism group of $V_i$. Assume that the
action of $G_1$ on $V_1$ satisfies \eqref{weakcondition}. Then any
isomorphism $f\colon V_1^{G_1}\to V_2^{G_2}$ extends to an isomorphism
$t\colon V_1\to V_2$ with $tG_1t^{-1}=G_2$.
\end{corollary}

\begin{proof}
By Proposition~\ref{lagrangian}, $V_i^{G_i}$ is strongly
rational and $\mathcal{E}_{V_i^{G_i}}$ is a Lagrangian subcategory of
$\mathcal{C}_{V_i^{G_i}}$. Since $f^*$ is a braided tensor equivalence,
$f^*(\mathcal{E}_{V_2^{G_2}})$ is a Lagrangian subcategory of
$\mathcal{C}_{V_1^{G_1}}$. Applying Lemma~\ref{unique} to
\eqref{orbcenter} for $V_1$ and $G_1$, we obtain \eqref{pullback}.
The result follows from Theorem~\ref{alglift}.
\end{proof}

We next consider the restriction map without any assumption on the
abelian normal subgroups of $G$.

\begin{corollary}\label{finite}
Let $V$ be a simple vertex operator algebra of CFT type and $G$ be a finite automorphism group of $V$. Assume that $V^G$ is strongly rational. Then the
kernel of the restriction map
\[
 r\colon N_{\operatorname{Aut}(V)}(G)\longrightarrow\operatorname{Aut}(V^G),
 \qquad s\longmapsto s|_{V^G}
\]
is $G$ and its image has finite index.
In particular, if $\operatorname{Aut}(V)$ is finite, so is
$\operatorname{Aut}(V^G)$. If $V$ is a strongly rational
holomorphic vertex operator algebra, the index is no bigger than the number of
Lagrangian subcategories of $\mathcal{C}_{V^G}$.
\end{corollary}

\begin{proof}
The kernel of this restriction map is $G$ following from \cite[Theorem~6.9]{DJX}. Let
$\mathcal{S}$ be the set of equivalence classes of irreducible
$V^G$-modules occurring in $V$. We have a right action of
$\operatorname{Aut}(V^G)$ on the set of equivalence classes of irreducible
$V^G$-modules given by $[M]\cdot f=[M\circ f]$. By Theorem~\ref{alglift},
$f$ extends to an automorphism of $V$ if and only if
$\mathcal{S}\cdot f=\mathcal{S}$, and any such extension normalizes $G$.
Thus $\operatorname{Im}r$ is the stabilizer of $\mathcal{S}$ and
\[
 [\operatorname{Aut}(V^G):\operatorname{Im}r]
 =|\{\mathcal{S}\cdot f\mid f\in\operatorname{Aut}(V^G)\}|.
\]
This number is finite since there are only finitely many inequivalent
irreducible $V^G$-modules. If $\operatorname{Aut}(V)$ is finite, so is
$\operatorname{Im}r$ and hence $\operatorname{Aut}(V^G)$.

If $V$ is a strongly rational holomorphic vertex operator algebra, then by Proposition~\ref{lagrangian}, $f^*(\mathcal{E}_{V^G})$ is Lagrangian. Its simple objects have
precisely the classes in $\mathcal{S}\cdot f$. Thus the index of $\operatorname{Im}r$ in $\operatorname{Aut}(V^G)$ is at most the number of
Lagrangian subcategories of $\mathcal{C}_{V^G}$.
\end{proof}

\begin{proof}[Proof of Theorem~\ref{general}]
Take $s\in\operatorname{Aut}(V)$ satisfying $sGs^{-1}=H$. Then $sV^G=V^H$ and
$s|_{V^G}\colon V^G\to V^H$ is an isomorphism. By \eqref{kernel}, we have
$s|_{V^G}=s'|_{V^G}$ for $s'\in\operatorname{Aut}(V)$ if and only if $sG=s'G$.
Thus the map in \eqref{transporter} is well-defined and injective.
Let $f\colon V^G\to V^H$ be an isomorphism. For $V_1=V_2=V$, $G_1=G$ and $G_2=H$, it follows from Corollary~\ref{hololift} that there exists $s\in\operatorname{Aut}(V)$ such that $s|_{V^G}=f$ and $sGs^{-1}=H$.
This proves \eqref{transporter}. In particular, $V^G$ and $V^H$ are isomorphic if and only if $G$ and $H$
are conjugate in $\operatorname{Aut}(V)$.
Take $H=G$, then we get \eqref{normalizer}.
\end{proof}

\begin{proof}[Proof of Theorem~\ref{reconstruction}]
It follows from Proposition~\ref{lagrangian} that $V^G$ is
strongly rational and $\mathcal{E}_{V^G}$ is a Lagrangian subcategory of
$\mathcal{C}_{V^G}$. As $f\colon V^G\to X^K$ is an isomorphism, $X^K$ is also
a strongly rational vertex operator algebra.

We claim that $X$ is of CFT type. It can be deduced from \cite[Corollary~2.5]{DLM1} that $X$ is
a direct sum of irreducible $X^K$-modules and $X^K$ occurs with
multiplicity one. Let $M$ be an irreducible $X^K$-module occurring in
$X$ which is not isomorphic to $X^K$. Then $M\circ f$ is an irreducible
$V^G$-module not isomorphic to $V^G$, and its conformal weight is
positive by Remark~\ref{positive}. Since $f$ preserves the Virasoro
element, $M$ and $M\circ f$ have the same conformal weight. As $X^K$ is
of CFT type and occurs with multiplicity one, $X$ is of CFT type.

By \eqref{functor} applied to $X$ and $K$,
$\mathcal{E}_{X^K}$ is braided equivalent to $\operatorname{Rep}(K)$.
Thus $f^*(\mathcal{E}_{X^K})$ is a symmetric fusion subcategory of
$\mathcal{C}_{V^G}$. Since the action of $G$ on $V$ satisfies
\eqref{weakcondition}, Lemma~\ref{unique} gives
\[
              X\circ f\in f^*(\mathcal{E}_{X^K})\subseteq\mathcal{E}_{V^G}.
\]
Regard $X$ as an extension of $V^G$ by the embedding
$V^G\xrightarrow{f}X^K\subseteq X$. By Proposition~\ref{overU} there exist
a subgroup $H$ of $G$ and an isomorphism $t\colon V^H\to X$ such that
$t|_{V^G}=f$.

Since $K$ fixes $X^K$ pointwise, $t^{-1}Kt$ fixes $V^G$ pointwise. By
Proposition~\ref{emb}, the restriction map from $N_G(H)$ onto the
group of automorphisms of $V^H$ fixing $V^G$ pointwise has kernel $H$.
Let $L$ be the inverse image of $t^{-1}Kt$ under this map. Then
$H\leq L\leq N_G(H)$ and
\[
            V^L=(V^H)^{t^{-1}Kt}=t^{-1}(X^K)=V^G.
\]
By the Galois correspondence \cite{DM}, \cite[Theorem~1]{HMT}, $L=G$. Thus $H$ is normal
in $G$ and $t^{-1}Kt=G/H$. By Proposition~\ref{overU}, the conjugacy
class of $H$ in $G$ is uniquely determined by $(X,f)$. Since $H$ is
normal, $H$ is uniquely determined by $f$.
\end{proof}

We now determine which irreducible $V^G$-modules occur in $V$ in
terms of conformal weights and fusion rules.

\begin{proposition}\label{integralweights}
Let $V$ be a strongly rational holomorphic vertex operator algebra and
$G$ a finite automorphism group of $V$. Assume that the action of $G$ on
$V$ satisfies \eqref{weakcondition}.
Let $M$ be an irreducible $V^G$-module. Then $M$ occurs in $V$ if and
only if the following conditions hold.
\begin{itemize}
\item[\textup{(1)}] The conformal weight of $M$ is an integer.
\item[\textup{(2)}] The conformal weight of every irreducible $V^G$-module
occurring in $M\boxtimes M$ is an integer.
\end{itemize}
\end{proposition}

\begin{proof}
Suppose that $M$ occurs in $V$. Since $\mathcal{E}_{V^G}$ is a fusion
subcategory of $\mathcal{C}_{V^G}$, every irreducible $V^G$-module
occurring in $M\boxtimes M$ also occurs in $V$. As $V$ is integrally
graded, both (1) and (2) hold.

Conversely, assume that (1) and (2) hold. By
Proposition~\ref{lagrangian}, $V^G$ is strongly rational. In particular,
$M\boxtimes M$ is completely reducible. Since the twist on a
$V^G$-module $N$ is $\theta_N=e^{2\pi iL(0)}$, we have
$\theta_M=\operatorname{id}_M$ and
$\theta_{M\boxtimes M}=\operatorname{id}_{M\boxtimes M}$. By the
balancing identity \cite[Theorem~4.1]{Hua},
\[
 c_{M,M}^2=\theta_{M\boxtimes M}
 (\theta_M^{-1}\boxtimes\theta_M^{-1})=\operatorname{id}_{M\boxtimes M}.
\]

Let $\mathcal{F}$ be the fusion subcategory of $\mathcal{C}_{V^G}$
generated by $M$. We claim that $\mathcal{F}$ is symmetric. Indeed,
by \cite[Lemma~2.8]{Mu}, the objects centralizing $M$ form a fusion
subcategory. Since $M$ centralizes itself, every object of
$\mathcal{F}$ centralizes $M$. Thus $M$ belongs to
$C_{\mathcal{C}_{V^G}}(\mathcal{F})$. As this centralizer is also a
fusion subcategory, it contains $\mathcal{F}$. This proves the claim.

By Proposition~\ref{lagrangian}, $\mathcal{E}_{V^G}$ is a Lagrangian
subcategory of $\mathcal{C}_{V^G}$ braided equivalent to
$\operatorname{Rep}(G)$. Since the action of $G$ on $V$ satisfies
\eqref{weakcondition}, Lemma~\ref{unique} gives
$\mathcal{F}\subseteq\mathcal{E}_{V^G}$.
In particular, $M$ occurs in $V$.
\end{proof}

\section{The moonshine module}\label{voa}

We return to $V=V^\natural$. The vertex operator algebra $V$ is simple and
of CFT type, and $\operatorname{Aut}(V)=\mathbb{M}$ \cite{FLM}. Any irreducible
$V$-module is isomorphic to $V$ \cite[Theorem~13]{Do}. In particular, $V$ is
isomorphic to its contragredient module. Moreover, $V$ is regular
\cite[Corollary~3.14]{DLM2}, hence rational, and $V$ is $C_2$-cofinite
\cite[Proposition~12.4]{DLM3}; see also \cite[Theorem~4.5]{ABD}.
Thus $V$ is a strongly rational holomorphic vertex operator algebra.
For each $G\leq\mathbb{M}$, $V^G$ is strongly rational by
\cite[Theorem~1.4]{Rie}, \cite[Theorem~2.1]{DRW}.
Thus the results of Sections~\ref{ext} and \ref{alg} hold for $V$ and $G$.
We use the notation of Section~\ref{ext}.

We give two proofs of Theorem~\ref{main}. The first proof uses the
uniqueness of the Lagrangian subcategory and the second proof uses
Proposition~\ref{integralweights}.

\begin{proof}[First proof of Theorem~\ref{main}]
Let $\sigma\in\operatorname{Aut}(V^{\mathbb{M}})$. It follows from
Proposition~\ref{lagrangian} that $\mathcal{E}_{V^{\mathbb{M}}}$ is a
Lagrangian subcategory of $\mathcal{C}_{V^{\mathbb{M}}}$ braided
equivalent to $\operatorname{Rep}(\mathbb{M})$. As $\sigma^*$ is a
braided tensor equivalence, we know that $\sigma^*(\mathcal{E}_{V^{\mathbb{M}}})$ is
also a Lagrangian subcategory of $\mathcal{C}_{V^{\mathbb{M}}}$. Since
$\mathbb{M}$ is nonabelian simple, it has no nontrivial abelian normal
subgroup. By Lemma~\ref{unique}, $\mathcal{E}_{V^{\mathbb{M}}}$ is the
unique Lagrangian subcategory of $\mathcal{C}_{V^{\mathbb{M}}}$. Therefore, we
obtain \eqref{pullback} for $f=\sigma$. It can be inferred from Theorem~\ref{alglift} that $\sigma$ extends to an
automorphism of $V$. As
$\operatorname{Aut}(V)=\mathbb{M}$, we have $\sigma=1$.
\end{proof}

\begin{proof}[Second proof of Theorem~\ref{main}]
Let $\sigma\in\operatorname{Aut}(V^{\mathbb{M}})$. For any irreducible
$V^{\mathbb{M}}$-module $M$, $M$ and $M\circ\sigma$ have the same
conformal weight since $\sigma$ fixes the Virasoro element. Moreover,
\[
 (M\circ\sigma)\boxtimes(M\circ\sigma)\cong(M\boxtimes M)\circ\sigma
\]
by the proof of Theorem~\ref{alglift}. Since $\mathbb{M}$ is nonabelian
simple, the action of $\mathbb{M}$ on $V$ satisfies \eqref{weakcondition}.
By Proposition~\ref{integralweights},
$M$ occurs in $V$ if and only if $M\circ\sigma$ occurs in $V$.
Thus $\sigma$ extends to an automorphism of $V$ by
Theorem~\ref{alglift}. Since $\operatorname{Aut}(V)=\mathbb{M}$, we have
$\sigma=1$.
\end{proof}

\begin{proof}[Proof of Theorem~\ref{recover}]
Let $f\colon V^{\mathbb{M}}\to X^K$ be an isomorphism. Since the action of
$\mathbb{M}$ on $V$ satisfies \eqref{weakcondition}, by
Theorem~\ref{reconstruction} there is
a normal subgroup $H$ of $\mathbb{M}$ such that $f$ extends to an
isomorphism $t\colon V^H\to X$ and $t(\mathbb{M}/H)t^{-1}=K$.
Since $K\ne1$, $H$ is a proper normal subgroup of $\mathbb{M}$. Thus
$H=1$ as $\mathbb{M}$ is simple. It follows that $t\colon V\to X$ is an
isomorphism extending $f$ and
\[
 K=t\mathbb{M}t^{-1}=t\operatorname{Aut}(V)t^{-1}
   =\operatorname{Aut}(X)\cong\mathbb{M}.
\]
\end{proof}

If $X$ is a strongly rational holomorphic vertex operator algebra, the
assumption $K\ne1$ in Theorem~\ref{recover} is automatic. Indeed, if $V^{\mathbb{M}}\cong X^K$,
then by Proposition~\ref{lagrangian},
\[
 |K|^2=\operatorname{FPdim}(\mathcal{C}_{X^K})
      =\operatorname{FPdim}(\mathcal{C}_{V^{\mathbb{M}}})=|\mathbb{M}|^2.
\]

\begin{proof}[Proof of Corollary~\ref{moonshine}]
Since $\operatorname{Aut}(V)=\mathbb{M}$ is finite,
$\operatorname{Aut}(V^G)$ is finite by Corollary~\ref{finite}.
The remaining assertions follow from Theorem~\ref{general}.
\end{proof}

\begin{proof}[Proof of Corollary~\ref{thompson}]
Let $g$ be a $3C$-element of $\mathbb{M}$ and $A=\langle g\rangle$.
By \cite[Proposition~2.3 and Table~2]{DLPP},
\[
              L=N_{\mathbb{M}}(A)=S_3\times\mathrm{Th}
\]
is a maximal subgroup of $\mathbb{M}$. Since $A$ is normal in $L$,
its projection on $\mathrm{Th}$ is an abelian normal subgroup of
$\mathrm{Th}$ and is trivial. Thus $A$ is the subgroup of order $3$ of
$S_3$. It is the only nontrivial abelian normal subgroup of $S_3$.

Let $[\alpha]$ be the associator class of the action of $S_3$ on $V$.
We show that $[\alpha]|_A\ne0$. The corresponding result in the setting
of conformal nets was obtained in \cite[Lemma~3.2.5]{JF}. We give a
proof by computing the conformal weight $\rho_g$ of the unique
irreducible $g$-twisted $V$-module $V(g)$.

Let $q=e^{2\pi i\tau}$. By \cite[\S11.1]{Miy},
\[
 T_g(\tau)=\operatorname{tr}_V gq^{L(0)-1}
          =\operatorname{ch}_{V_{E_8}}(3\tau),
\]
where $V_{E_8}$ is the lattice vertex operator algebra associated to the
root lattice $E_8$ and
$\operatorname{ch}_{V_{E_8}}(\tau)=\operatorname{tr}_{V_{E_8}}q^{L(0)-1/3}$.
Since $V$ is holomorphic, by the modular invariance theorem
\cite[Theorem~13.1]{DLM3},
\[
 T_g(-1/\tau)=\gamma\,\operatorname{ch}_{V(g)}(\tau)
             =\gamma\,\operatorname{tr}_{V(g)}q^{L(0)-1}
\]
for some nonzero constant $\gamma$. As $V_{E_8}$ is holomorphic, its
character is invariant under $\tau\mapsto-1/\tau$. Indeed, it follows from \cite{Z} that the character is multiplied by a scalar, which is $1$ by taking $\tau=i$.
Therefore,
\[
 T_g(-1/\tau)=\operatorname{ch}_{V_{E_8}}(\tau/3)
             =q^{-1/9}(1+248q^{1/3}+\cdots).
\]
Compare the lowest powers of $q$. Then we have $\rho_g-1=-1/9$. So
$\rho_g=8/9$.

From Section~\ref{alg}, it follows that $[\alpha]|_A$ is the associator class of the
action of $A$ on $V$. Suppose that $[\alpha]|_A=0$. Then
$\mathcal{C}_{V^A}$ is braided equivalent to
$\mathcal{Z}(\operatorname{Vec}_A)$ by \eqref{orbcenter} applied to $A$,
where $\operatorname{Vec}_A$ has the trivial associativity isomorphism.
As $A$ is abelian, a simple object of
$\mathcal{Z}(\operatorname{Vec}_A)$ is a one-dimensional vector space of
some degree $a\in A$ whose half-braiding is given by a character $\chi$
of $A$, and the tensor product corresponds to the multiplication of the
pairs $(a,\chi)$. As $|A|=3$, every simple object of
$\mathcal{Z}(\operatorname{Vec}_A)$ is invertible and its third tensor
power is isomorphic to the unit object. Hence every irreducible
$V^A$-module $M$ is a simple current and
$M\boxtimes M\boxtimes M\cong V^A$.

Recall that the twist on a $V^A$-module $N$ is
$\theta_N=e^{2\pi iL(0)}$. For simple currents $M$ and $N$, the modules
$M$, $N$ and $M\boxtimes N$ are irreducible. Hence $\theta_M$,
$\theta_N$, $\theta_{M\boxtimes N}$ and $c_{N,M}\circ c_{M,N}$ act as
scalars, which we denote by the same symbols and by $b(M,N)$. By the
hexagon identities, $b$ is multiplicative in each variable. The
balancing identity \cite[Theorem~4.1]{Hua} gives
$\theta_{M\boxtimes N}=b(M,N)\theta_M\theta_N$. Since $\theta_{V^A}=1$
and $b(M,V^A)=1$, we obtain
\[
 1=\theta_{M\boxtimes M\boxtimes M}=b(M,M)^3\theta_M^3
  =b(M,M\boxtimes M\boxtimes M)\theta_M^3=\theta_M^3
\]
for every irreducible $V^A$-module $M$. Hence the conformal weight of
$M$ belongs to $\frac13\mathbb Z$. As $V^A$ is strongly rational, $V(g)$
is a direct sum of irreducible $V^A$-modules. Thus
$\rho_g\in\frac13\mathbb Z$, contradicting $\rho_g=8/9$. This proves
that $[\alpha]|_A\ne0$. For the conformal weights of the irreducible
$V^A$-modules see \cite[Theorem~5.13]{EMS}.

It follows that the action of $S_3$ satisfies \eqref{weakcondition}.
The action of $\mathrm{Th}$ satisfies \eqref{weakcondition} since
$\mathrm{Th}$ is nonabelian simple. Both $N_{\mathbb{M}}(S_3)$ and
$N_{\mathbb{M}}(\mathrm{Th})$ contain $L$ and are proper subgroups of
$\mathbb{M}$ by the simplicity of $\mathbb{M}$. By the maximality of
$L$, both are equal to $L$. Now Corollary~\ref{moonshine} gives
\[
 \operatorname{Aut}(V^{S_3})\cong L/S_3\cong\mathrm{Th},\qquad
 \operatorname{Aut}(V^{\mathrm{Th}})\cong L/\mathrm{Th}\cong S_3.
\]
In both cases the isomorphism from the other direct factor to the
automorphism group is given by restriction.
\end{proof}

We give two consequences of Theorem~\ref{main}. Denote by
$\operatorname{Der}(V^{\mathbb{M}})$ the Lie algebra of derivations of
$V^{\mathbb{M}}$ as in \cite[\S3]{DG}.

\begin{corollary}\label{der}\label{stabW}
\begin{itemize}
\item[\textup{(1)}] We have $\operatorname{Der}(V^{\mathbb{M}})=0$.
\item[\textup{(2)}] Let $H,K\leq\mathbb{M}$. The map $sH\mapsto s|_{V^H}$ is a
bijection from $\{sH\mid s\in\mathbb{M},\ sHs^{-1}=K\}$ to the set of
isomorphisms $f\colon V^H\to V^K$ such that $f(V^{\mathbb{M}})=V^{\mathbb{M}}$. In particular,
the stabilizer of $V^{\mathbb{M}}$ in $\operatorname{Aut}(V^H)$ is isomorphic to
$N_{\mathbb{M}}(H)/H$.
\end{itemize}
\end{corollary}

\begin{proof}
Let $D\in\operatorname{Der}(V^{\mathbb{M}})$. Since $e^{aD}\in\operatorname{Aut}(V^{\mathbb{M}})$
for all $a\in\mathbb{C}$ \cite[\S3]{DG}, we have $e^{aD}=1$ by
Theorem~\ref{main}. Taking the coefficient of $a$ gives $D=0$.

By Theorem~\ref{main}, any isomorphism $f\colon V^H\to V^K$ with
$f(V^{\mathbb{M}})=V^{\mathbb{M}}$ is the identity on $V^{\mathbb{M}}$. Thus (2) follows from
Proposition~\ref{emb} with $G=\mathbb{M}$, taking $K=H$ for the last
assertion.
\end{proof}

\begin{corollary}\label{intermediate}
Let $(X,\eta)$ be an extension of $V^{\mathbb{M}}$ with $X$ simple. Then $X$ belongs
to a symmetric fusion subcategory of $\mathcal{C}_{V^{\mathbb{M}}}$ if and only if
$\eta$ extends to an isomorphism $t\colon V^H\to X$ for some subgroup
$H$ of $\mathbb{M}$.
\end{corollary}

\begin{proof}
By Proposition~\ref{lagrangian}, $\mathcal{E}_{V^{\mathbb{M}}}$ is Lagrangian. Since
$\mathbb{M}$ is nonabelian simple, every symmetric fusion subcategory
of $\mathcal{C}_{V^{\mathbb{M}}}$ is contained in $\mathcal{E}_{V^{\mathbb{M}}}$ by Lemma~\ref{unique}.
Thus if $X$ belongs to such a subcategory, Proposition~\ref{overU} gives
$H$ and $t$. Conversely, if $t$ exists, then $X\cong V^H$ as $V^{\mathbb{M}}$-modules.
Since $V^H\subseteq V$, $X$ belongs to the symmetric fusion subcategory
$\mathcal{E}_{V^{\mathbb{M}}}$.
\end{proof}

For $i=1,2$ let $X_i$ be a simple unitary vertex operator algebra of
CFT type with conjugate linear involution $\phi_i$ and inner product
$(\cdot,\cdot)_i$ \cite[Definition~2.2]{DL}. We take the inner product
to be linear in the first variable and $(\mathbf{1},\mathbf{1})_i=1$.
For $X_1=X_2$ with finite automorphism group the following result is
contained in \cite[Theorem~5.21]{CKLW}.

\begin{proposition}\label{forms}
Let $t\colon X_1\to X_2$ be an isomorphism of vertex operator algebras.
If $a=\phi_1t^{-1}\phi_2t$ has finite order, then $t$ is unitary and
$t\phi_1=\phi_2t$. In particular, this holds if $\operatorname{Aut}(X_1)$ is finite.
\end{proposition}

\begin{proof}
Since $\phi_1$ and $t^{-1}\phi_2t$ are conjugate linear automorphisms of
$X_1$, their product $a$ belongs to $\operatorname{Aut}(X_1)$.
The normalized invariant bilinear forms $(tu,\phi_2tv)_2$ and $(u,\phi_1v)_1$ on $X_1$ coincide by
\cite[Theorem~3.1]{Li}. Replacing $v$ by $t^{-1}\phi_2tv$ gives
\[
                 (tu,tv)_2=(u,av)_1,\qquad u,v\in X_1.
\]
Since $a$ has finite order, it is diagonalizable and its eigenvalues
are roots of unity. If $av=\lambda v$ with $v\ne0$, then
$\overline\lambda=(tv,tv)_2/(v,v)_1>0$. Thus $a=1$, proving both assertions.
\end{proof}

By \cite[Theorem~4.15]{DL}, $V$ is unitary. Since $\operatorname{Aut}(V)=\mathbb{M}$
is finite, Proposition~\ref{forms} shows that $\mathbb{M}$ preserves the
inner product and commutes with the involution. Thus each $V^G$ inherits
the unitary structure of $V$ \cite[Proposition~2.6]{DL}. By
Corollary~\ref{moonshine}, $\operatorname{Aut}(V^G)$ is finite. Hence every
isomorphism $V^G\to V^H$ with $G,H\leq\mathbb{M}$ is unitary by
Proposition~\ref{forms}.

In the notation of Proposition~\ref{overU}, suppose that $V^H$ and $X$
are unitary with involutions $\phi_1$ and $\phi_2$ such that
$\phi_1(V^G)=V^G$ and $\phi_2\eta=\eta\phi_1|_{V^G}$. Since $t|_{V^G}=\eta$,
$\phi_1t^{-1}\phi_2t$ fixes $V^G$ pointwise. By Proposition~\ref{emb},
the pointwise stabilizer of $V^G$ in $\operatorname{Aut}(V^H)$ is
isomorphic to $N_G(H)/H$ and hence finite. Thus $t$ is unitary by
Proposition~\ref{forms}.

\medskip
\noindent\textbf{Acknowledgments.}
The authors are grateful to Chao Yang for a careful reading of the manuscript and for valuable discussions.

\medskip
\noindent\textbf{Declaration of generative AI and AI-assisted technologies in the
manuscript preparation process.}
During the preparation of this work the authors used Codex (OpenAI) and
Claude (Anthropic) in order to review the manuscript, to improve the
exposition, to search the literature, to check the references and to
compare the cited results with the published versions. The authors take full responsibility
for the content of this paper.
\raggedbottom


\begin{thebibliography}{CKLW}
\raggedright

\bibitem[ABD]{ABD} T.~Abe, G.~Buhl and C.~Dong,
\emph{Rationality, regularity, and $C_2$-cofiniteness},
Trans. Amer. Math. Soc. \textbf{356} (2004), 3391--3402.

\bibitem[CM]{CM} S.~Carnahan and M.~Miyamoto,
\emph{Regularity of fixed-point vertex operator subalgebras},
preprint (2018). \href{https://arxiv.org/abs/1603.05645v4}{\texttt{arXiv:1603.05645v4}}.

\bibitem[CKLW]{CKLW} S.~Carpi, Y.~Kawahigashi, R.~Longo and M.~Weiner,
\emph{From vertex operator algebras to conformal nets and back},
Mem. Amer. Math. Soc. \textbf{254} (2018), no.~1213.

\bibitem[CKM]{CKM} T.~Creutzig, S.~Kanade and R.~McRae,
\emph{Tensor categories for vertex operator superalgebra extensions},
Mem. Amer. Math. Soc. \textbf{295} (2024), no.~1472.

\bibitem[DMNO]{DMNO} A.~Davydov, M.~Müger, D.~Nikshych and V.~Ostrik,
\emph{The Witt group of non-degenerate braided fusion categories},
J. Reine Angew. Math. \textbf{677} (2013), 135--177.

\bibitem[De]{De} P.~Deligne,
\emph{Cat\'egories tensorielles},
Mosc. Math. J. \textbf{2} (2002), 227--248.

\bibitem[DLPP]{DLPP} H.~Dietrich, M.~Lee, A.~Pisani and T.~Popiel,
\emph{Explicit construction of the maximal subgroups of the Monster},
J. Algebra \textbf{689} (2026), 862--895.

\bibitem[Do]{Do} C.~Dong,
\emph{Representations of the moonshine module vertex operator algebra},
Contemp. Math. \textbf{175} (1994), 27--36.

\bibitem[DG]{DG} C.~Dong and R.~L.~Griess, Jr.,
\emph{Automorphism groups and derivation algebras of finitely generated vertex operator algebras},
Michigan Math. J. \textbf{50} (2002), 227--239.

\bibitem[DJX]{DJX} C.~Dong, X.~Jiao and F.~Xu,
\emph{Quantum dimensions and quantum Galois theory},
Trans. Amer. Math. Soc. \textbf{365} (2013), 6441--6469.

\bibitem[DLM1]{DLM1} C.~Dong, H.~Li and G.~Mason,
\emph{Compact automorphism groups of vertex operator algebras},
Internat. Math. Res. Notices \textbf{1996}, no.~18, 913--921.

\bibitem[DLM2]{DLM2} C.~Dong, H.~Li and G.~Mason,
\emph{Regularity of rational vertex operator algebras},
Adv. Math. \textbf{132} (1997), 148--166.

\bibitem[DLM3]{DLM3} C.~Dong, H.~Li and G.~Mason,
\emph{Modular-invariance of trace functions in orbifold theory and generalized moonshine},
Comm. Math. Phys. \textbf{214} (2000), 1--56.

\bibitem[DLMM]{DLMM} C.~Dong, H.~Li, G.~Mason and P.~Montague,
\emph{The radical of a vertex operator algebra},
in: Proc. of the Conference on the Monster and Lie algebras at The Ohio State University, May 1996,
ed. by J.~Ferrar and K.~Harada, Walter de Gruyter, Berlin--New York, 1998, 17--25.

\bibitem[DL]{DL} C.~Dong and X.~Lin,
\emph{Unitary vertex operator algebras},
J. Algebra \textbf{397} (2014), 252--277.

\bibitem[DM1]{DM} C.~Dong and G.~Mason,
\emph{On quantum Galois theory},
Duke Math. J. \textbf{86} (1997), 305--321.

\bibitem[DM2]{DM2} C.~Dong and G.~Mason,
\emph{Rational vertex operator algebras and the effective central charge},
Int. Math. Res. Not. \textbf{2004}, no.~56, 2989--3008.

\bibitem[DNR]{DNR} C.~Dong, S.-H.~Ng and L.~Ren,
\emph{Orbifolds and minimal modular extensions},
Adv. Math. \textbf{462} (2025), 110103.

\bibitem[DRW]{DRW} C.~Dong, L.~Ren and H.~Wang,
\emph{Finite groups as full automorphism groups of holomorphic vertex operator algebras},
preprint (2026). \href{https://arxiv.org/abs/2612.41424v1}{\texttt{arXiv:2612.41424v1}}.

\bibitem[DRX]{DRX} C.~Dong, L.~Ren and F.~Xu,
\emph{On orbifold theory},
Adv. Math. \textbf{321} (2017), 1--30.

\bibitem[DRY]{DRY} C.~Dong, L.~Ren and C.~Yang,
\emph{Orbifold theory for vertex algebras and Galois correspondence},
J. Algebra \textbf{647} (2024), 144--171.

\bibitem[DSW]{DSW} C.~Dong, K.~Sun and H.~Wang,
\emph{Holomorphic integer-graded vertex operator superalgebras are purely even},
preprint (2026). \href{https://arxiv.org/abs/2611.12417v1}{\texttt{arXiv:2611.12417v1}}.

\bibitem[DGNO]{DGNO} V.~Drinfeld, S.~Gelaki, D.~Nikshych and V.~Ostrik,
\emph{On braided fusion categories I},
Selecta Math. (N.S.) \textbf{16} (2010), 1--119.

\bibitem[EMS]{EMS} J.~van Ekeren, S.~Möller and N.~R.~Scheithauer,
\emph{Construction and classification of holomorphic vertex operator algebras},
J. Reine Angew. Math. \textbf{759} (2020), 61--99.

\bibitem[FHL]{FHL} I.~B.~Frenkel, Y.-Z.~Huang and J.~Lepowsky,
\emph{On axiomatic approaches to vertex operator algebras and modules},
Mem. Amer. Math. Soc. \textbf{104} (1993), no.~494.

\bibitem[FLM]{FLM} I.~Frenkel, J.~Lepowsky and A.~Meurman,
\emph{Vertex Operator Algebras and the Monster},
Pure and Applied Mathematics, vol.~134, Academic Press, Boston, 1988.

\bibitem[Gr]{Gr} R.~L.~Griess, Jr.,
\emph{The friendly giant},
Invent. Math. \textbf{69} (1982), 1--102.

\bibitem[HMT]{HMT} A.~Hanaki, M.~Miyamoto and D.~Tambara,
\emph{Quantum Galois theory for finite groups},
Duke Math. J. \textbf{97} (1999), 541--544.

\bibitem[Hu]{Hua} Y.-Z.~Huang,
\emph{Rigidity and modularity of vertex tensor categories},
Commun. Contemp. Math. \textbf{10} (2008), suppl.~1, 871--911.

\bibitem[HKL]{HKL} Y.-Z.~Huang, A.~Kirillov, Jr. and J.~Lepowsky,
\emph{Braided tensor categories and extensions of vertex operator algebras},
Comm. Math. Phys. \textbf{337} (2015), 1143--1159.

\bibitem[HL1]{HL1} Y.-Z.~Huang and J.~Lepowsky,
\emph{A theory of tensor products for module categories for a vertex operator algebra, I},
Selecta Math. (N.S.) \textbf{1} (1995), 699--756.

\bibitem[HL2]{HL2} Y.-Z.~Huang and J.~Lepowsky,
\emph{A theory of tensor products for module categories for a vertex operator algebra, III},
J. Pure Appl. Algebra \textbf{100} (1995), 141--171.

\bibitem[JF]{JF} T.~Johnson-Freyd,
\emph{The moonshine anomaly},
Comm. Math. Phys. \textbf{365} (2019), 943--970.

\bibitem[Ki]{Ki} A.~Kirillov, Jr.,
\emph{Modular categories and orbifold models},
Comm. Math. Phys. \textbf{229} (2002), 309--335.

\bibitem[KO]{KO} A.~Kirillov, Jr. and V.~Ostrik,
\emph{On a $q$-analogue of the McKay correspondence and the ADE classification of $\widehat{\mathfrak{sl}}_2$ conformal field theories},
Adv. Math. \textbf{171} (2002), 183--227.

\bibitem[LS]{LS} C.~H.~Lam and H.~Shimakura,
\emph{Extra automorphisms of cyclic orbifolds of lattice vertex operator algebras},
J. Pure Appl. Algebra \textbf{228} (2024), no.~2, 107454.

\bibitem[Li]{Li} H.~Li,
\emph{Symmetric invariant bilinear forms on vertex operator algebras},
J. Pure Appl. Algebra \textbf{96} (1994), 279--297.

\bibitem[Mc1]{McR} R.~McRae,
\emph{On the tensor structure of modules for compact orbifold vertex operator algebras},
Math. Z. \textbf{296} (2020), 409--452.

\bibitem[Mc2]{McR2} R.~McRae,
\emph{Twisted modules and $G$-equivariantization in logarithmic conformal field theory},
Comm. Math. Phys. \textbf{383} (2021), 1939--2019.

\bibitem[Mi1]{Miy} M.~Miyamoto,
\emph{A new construction of the moonshine vertex operator algebra over the real number field},
Ann. of Math. (2) \textbf{159} (2004), 535--596.

\bibitem[Mi2]{Mi}\leavevmode M.~Miyamoto,
\emph{$C_2$-cofiniteness of cyclic-orbifold models},
Comm. Math. Phys. \textbf{335} (2015), 1279--1286.

\bibitem[Mu]{Mu} M.~Müger,
\emph{On the structure of modular categories},
Proc. London Math. Soc. (3) \textbf{87} (2003), 291--308.

\bibitem[NN]{NN} D.~Naidu and D.~Nikshych,
\emph{Lagrangian subcategories and braided tensor equivalences of twisted quantum doubles of finite groups},
Comm. Math. Phys. \textbf{279} (2008), 845--872.

\bibitem[NNW]{NNW} D.~Naidu, D.~Nikshych and S.~Witherspoon,
\emph{Fusion subcategories of representation categories of twisted quantum doubles of finite groups},
Int. Math. Res. Not. \textbf{2009}, no.~22, 4183--4219.

\bibitem[NR]{NR} D.~Nikshych and B.~Riepel,
\emph{Categorical Lagrangian Grassmannians and Brauer--Picard groups of pointed fusion categories},
J. Algebra \textbf{411} (2014), 191--214.

\bibitem[Pa]{Pa} B.~Pareigis,
\emph{On braiding and dyslexia},
J. Algebra \textbf{171} (1995), 413--425.

\bibitem[Ri]{Rie} A.~Riesen,
\emph{Associated varieties of finite-group orbifolds},
preprint (2026). \href{https://arxiv.org/abs/2611.03611v1}{\texttt{arXiv:2611.03611v1}}.

\bibitem[Sh]{Sh} H.~Shimakura,
\emph{Lifts of automorphisms of vertex operator algebras in simple current extensions},
Math. Z. \textbf{256} (2007), 491--508.

\bibitem[Ti]{Ti} J.~Tits,
\emph{On R.~Griess' ``friendly giant''},
Invent. Math. \textbf{78} (1984), 491--499.

\bibitem[Z]{Z} Y.~Zhu,
\emph{Modular invariance of characters of vertex operator algebras},
J. Amer. Math. Soc. \textbf{9} (1996), 237--302.

\end{thebibliography}
\end{document}